\documentclass[12pt]{amsart}
\usepackage{multicol}
\usepackage{amssymb}
\usepackage{mathtools}
\usepackage{amsmath}
\usepackage{amsthm}
\usepackage{mathrsfs}
\usepackage[inline]{enumitem}

\makeatletter
\def\@seccntformat#1{%
  \protect\textup{%
    \protect\@secnumfont
    \expandafter\protect\csname format#1\endcsname 
    \csname the#1\endcsname
    \protect\@secnumpunct
  }%
}

\theoremstyle{plain}
\newtheorem{thm}{Theorem}[section]
\newtheorem{lem}[thm]{Lemma}
\newtheorem{cor}[thm]{Corollary}

\theoremstyle{definition}
\newtheorem{dfn}[thm]{Definition}
\newtheorem*{exa}{Example}
\newtheorem*{rem}{Remark}

\newcommand{\righta}{($\Rightarrow$)}
\newcommand{\lefta}{($\Leftarrow$)}

\begin{document}
\title[Reflexivity Criteria and Minimality in Subtraction Games]
{Reflexivity Criteria and Minimality\\ in Subtraction Games}
\author[T. Maki]{Takuto Maki}
\address{
	Graduate School of Science and Engineering,
	Kagoshima University,
	Kagoshima 890-0065, Japan
}
\email{takupi0311@gmail.com}
\date{}
\subjclass[2020]{
	91A46. 
}
\keywords{
	subtraction game, 
	reflexive game, 
	$\mathcal{P}$-position, 
	minimal subtraction set. 
}

\begin{abstract}

We propose a new criterion for reflexivity in subtraction games and show that every reflexive subtraction set is minimal among all subtraction sets with the same $\mathcal{P}$-positions. 
Let $S^*$ denote the set of all $\mathcal{P}$-positions of the subtraction game determined by $S$, excluding the zero vector $(0, 0, \ldots, 0)$. 
We say that $S$ is reflexive if $(S^*)^*=S$ (for example, Classical Nim is reflexive). 
While a powerful criterion for reflexivity was previously established by U. Larsson, we provide a new criterion. 
We give the following results regarding reflexivity: 
(1) Larsson's criterion can be easily deduced through our criterion; 
(2) when $S$ is reflexive, it is minimal among the family of subtraction  sets that share the same $\mathcal{P}$-positions. 
	These results are also a direct consequence of our criterion. 
\end{abstract}
\maketitle


\section{Introduction}
	In this paper, we propose a new criterion for reflexivity in subtraction games 
	and show that every reflexive subtraction set is minimal among all subtraction sets with the same $\mathcal{P}$-positions. 
	
	We fix $n \in \mathbb{N} = \{1, 2, \ldots\}$ and let $\mathcal{X}=(\mathbb{N}_0)^n$ be the set of all positions, where $\mathbb{N}_{0}=\mathbb{N}\cup\{0\}$. 
	For $S \subset \mathcal{X} \smallsetminus \{\vec{0}\}$, 
	we denote by $G(S)$ the normal-play $n$-pile subtraction game determined by $S$. 
	Namely, $G(S)$ is the game where $x-S$ is the set of successor positions of $x\in\mathcal{X}$ (the notation $x-S$ will be defined precisely in Section 2), and the last player to move wins. 
	Let $\mathcal{P}(S)$ and $\mathcal{N}(S)$ denote the sets of all $\mathcal{P}$-positions and $\mathcal{N}$-positions in $G(S)$, respectively. 
	In addition, we put $S^*=\mathcal{P}(S)\smallsetminus\{\vec{0}\}$. 
	We call $S^*$ the dual of $S$, and we say that $S$ is reflexive if $(S^*)^*=S$. 
	
	These concepts were introduced by Larsson, Hegarty, and Fraenkel \cite{Reflexivity}, and used to prove a conjecture of Duch\^{e}ne and Rigo \cite{Invariant-games}. 
	In addition, several criteria for this reflexivity were given by Larsson in \cite{Converge-of-dual}. 
	
	In this paper, we discuss the equivalence of the following three conditions
	(the precise definition of 
	$S^*+S$ and $S-S$ will be given in Section~2): 
	\begin{enumerate}
		\item[(a)] $S$ is reflexive. 
		\item[(b)] $\mathcal{X}=\{\vec{0}\}\sqcup S^*\sqcup S\sqcup (S^*+S)$. 
		\item[(c)] $(S- S)\smallsetminus\{\vec{0}\}\subset\mathcal{N}(S)$. 
	\end{enumerate}
	
	Here, the symbol $\sqcup$ denotes the disjoint union. 
	Namely, (b) and (c) are criteria for the reflexivity. 
	Condition (c) was provided by Larsson \cite{Converge-of-dual}, 
	but (b) is a new criterion. 
	That is, the following is the first main result: 
	
	\begin{thm}\label{thm:criteria-a-and-b-ab}
		For any subset $S\subset \mathcal{X}\smallsetminus\{\vec{0}\}$, 
		we have $(a)\Leftrightarrow(b)$. 
	\end{thm}
	Let us examine how these criteria work in practice with concrete examples. 
	
	\begin{exa}[Elementary School Nim]
		When $\mathcal{X}=\mathbb{N}_0$, the sets $S=\{1, 2, 3\}$ and $T=4\mathbb{N}$ are the duals of each other. 
		Namely, we have $S^* = T$ and $T^* = S$. 
		Thus, these are reflexive. 
		Let us refer to the game $G(S)$ as ``Elementary School Nim,'' 
		because it is a game frequently played by elementary school students. 
		For this $S$, we can verify (b) and (c) directly and easily. 
		Indeed, (b) follows from the calculation
		\[
			T+S=\{5, 6, 7, 9, 10, 11, 13, 14, 15, \ldots\},  
		\]
		immediately. 
		Furthermore, since $(S-S)\smallsetminus\{0\}=\{1, 2\}$ and $\mathcal{N}(S)=\{0, 4, 8, \ldots\}^c$, we have Condition (c). 
	\end{exa}
	
	\begin{exa}[Classical Nim]
		The subtraction set of Classical Nim is reflexive. 
		Indeed, the following two sets are dual to each other. 
		\begin{align*}
   			S&=\{(x_1,x_2, \ldots ,x_n)\mid\exists! i \le n, x_i > 0\}, \\
   			T&=\{(x_1,x_2, \ldots ,x_n)\mid x_1\oplus x_2\oplus\cdots\oplus x_n = 0\}\smallsetminus\{\vec{0}\}.
		\end{align*}
		Here, the operation $\oplus$ is the bitwise XOR operation. 

		The relation $S^* = T$ is well known \cite{Nim a game}. 
		On the other hand, the relation $T^*=S$ can be shown by verifying (b) and (c). 
		First, verifying (c) is straightforward. 
		Indeed, noting the definition of $S-S$ introduced in Section 2, $(S-S)\smallsetminus\{\vec{0}\}$ becomes $S$, 
		and any element of $S$ is always an $\mathcal{N}$-position, so that (c) holds. 
		However, verifying (b) is somewhat more involved. 
		The set $T+S$ is equal to
		\begin{align*}
			T+S=\{(x_1,x_2, \ldots ,x_n)\mid x_1\oplus x_2\oplus\cdots\oplus x_n > 0\}\smallsetminus S, 
		\end{align*}
		and Condition (b) follows from this. 
		However, understanding why this equation holds requires a somewhat involved process. 
	\end{exa}

	Thus, (c) seems more useful than (b) for testing reflexivity.
	Indeed, Larsson gave a list of typical reflexive subtraction games using (c) in \cite{Converge-of-dual}. 
	However, it is somewhat difficult to show the equivalence between (a) and (c) directly. 
	Instead, we can establish this relationship more clearly via (b). 

	Next, the following is our second main result: 

	\begin{thm}\label{thm:minimality-ab}
		For $S\subset\mathcal{X}\smallsetminus\{\vec{0}\}$,
		if $S$ is reflexive, then $S$ is minimal in $\mathscr{S}(\mathcal{P}(S))$. 
		Here, $\mathscr{S}(W)=\{S\subset\mathcal{X}\smallsetminus\{\vec{0}\} \mid \mathcal{P}(S) = W\}$. 
	\end{thm}

	We can see this theorem easily by using (b). 
	This further demonstrates the utility of our new criterion. 

	As seen above, the subtraction sets of Elementary School Nim and Classical Nim are reflexive. 
	Therefore, by Theorem~\ref{thm:minimality-ab}, these subtraction sets are minimal in the sense of Theorem~\ref{thm:minimality-ab} (we note that these are actually minimum). 
	It is easy to check the minimality of $\{1, 2, 3\}$ directly, but that of $\{(x_1,x_2, \ldots ,x_n)\mid \exists! i \le n, x_i > 0\}$ is not so trivial. 
	This fact demonstrates the utility of Theorem~\ref{thm:minimality-ab}. 
	It is remarkable that the reflexivity directly implies the minimality of a subtraction set. 
	
	Regarding extremal elements of $\mathscr{S}(W)$, 
	the author also gave the following results in \cite{External-element}: 
	\begin{enumerate}
		\item[(1)] $M\coloneqq(W-W)^c$ is maximum in $\mathscr{S}(W)$, if $\mathscr{S}(W)\neq\emptyset$. 
		\item[(2)] $\mathscr{S}(W)$ is non-empty, if and only if $\mathcal{P}(M)= W$. 
		\item[(3)] For $S\in\mathscr{S}(W)$, $S$ is minimum in $\mathscr{S}(W)$, if $(S-M)\cap\mathcal{P}(S)=\{\vec{0}\}$. 
		\item[(4)] $\mathscr{S}(W)$ is convex. 
	\end{enumerate}
	It is interesting to compare (3) with Theorem~\ref{thm:minimality-ab}. 
	On one hand, Theorem~\ref{thm:minimality-ab} means that the minimality of $S$ follows from (c). 
	On the other hand, (3) means that $S$ is a minimum element under the condition
	\begin{enumerate}
		\item[(c${}'$)] $(S-S_{\mathrm{max}})\smallsetminus\{\vec{0}\}\subset\mathcal{N}(S), $
	\end{enumerate}
	which is slightly stronger than (c). 
	We also note that the following description follows from (4), 
	when the minimum element exists: 
	\[
		\mathscr{S}(W)=\{S\subset\mathcal{X}\mid \mathrm{Min}(\mathscr{S}(W))\subset S \subset \mathrm{Max}(\mathscr{S}(W))\}. 
	\]
	Here, $\mathrm{Max}(\mathscr{S}(W))$ and $\mathrm{Min}(\mathscr{S}(W))$ are the maximum element and the minimum element of $\mathscr{S}(W)$, respectively. 
	The author thinks that it is remarkable that the reflexivity provides a key insight into such problems. 

	\begin{rem}
		There exist many reflexive subtraction games. 
		As mentioned above, Larsson gave a list of typical reflexive subtraction games (Corollary 1 in \cite{Converge-of-dual}). 
		He states that every lower ideal is reflexive. 
		This guarantees the reflexivity of simplicial complex Nim \cite{Simplicial-Nim}. 
		Since many well-known games, such as Classical Nim, Moore's Nim~\cite{A generalization of Nim}, and Circular Nim~\cite{Circular Nim games} are examples of simplicial complex Nim, these are all reflexive. 
		Therefore, by Theorem~\ref{thm:minimality-ab}, the subtraction sets of these games are also minimal among the subtraction sets with the same $\mathcal{P}$-positions. 
	\end{rem}

	\begin{rem}
		It should be noted that what is referred to as a ``subtraction game" in this paper is called an ``invariant game" in the previous studies \cite{Invariant-games}, \cite{Converge-of-dual}, \cite{Reflexivity}. 
		The invariance means that each available move in a game can be played anywhere inside the game-board. 
	\end{rem}


\section{Criterion for $\mathcal{P}(S)$}

	In this section, we characterize the set $\mathcal{P}(S)$ by a simple formula. 
	This characterization plays a crucial role in proving the main theorems. 
	
	In an impartial game, positions are referred to as $\mathcal{P}$-positions if they are winning for the previous player, and $\mathcal{N}$-positions if they are winning for the next player. 
	It is well known that every position is either a 
	$\mathcal{P}$-position or an $\mathcal{N}$-position. 
	Namely, we have $\mathcal{X} = \mathcal{P}\sqcup\mathcal{N}$, 
	where $\mathcal{X}$ is the set of all positions, 
	and $\mathcal{P}$ and $\mathcal{N}$ denote the sets of all $\mathcal{P}$-positions and $\mathcal{N}$-positions, respectively. 
	For these concepts, the following theorem is well known \cite{Winning Ways}: 
	
	\begin{thm}\label{thm:basic-principles}
		Let $A$ and $B$ be subsets of $\mathcal{X}$. 
		We have $A=\mathcal{P}$ and $B=\mathcal{N}$ if and only if we have $\mathcal{X}=A\sqcup B$ and the following two conditions: 
		\begin{enumerate}
			\item[\textup{(I)}] $\forall a\in A, \forall a'\in \mathcal{F}(a), a'\in B$. 
			\item[\textup{(II)}] $\forall b\in B, \exists b'\in \mathcal{F}(b), b'\in A$. 
		\end{enumerate}
	Here, we denote by $\mathcal{F}(x)$ the set of all positions that can be reached by a legal move from a position $x \in \mathcal{X}$. 
	\end{thm}

	In subtraction games, we can rewrite this theorem simply. 
	To explain this, we define some operations between sets of positions. 
	For $U, V\subset \mathcal{X}, u\in\mathcal{X}$, we put
	\begin{align*}
		&U+V\coloneqq \{x\in\mathcal{X}\mid \exists u\in U, \exists v\in V, x=u+v\}, \\
		&u+V\coloneqq \{x\in\mathcal{X}\mid \exists v\in V, x=u+v\}, \\
		&U-V\coloneqq \{x\in\mathcal{X}\mid \exists u\in U, \exists v\in V, x=u-v\}, \\
		&u-V\coloneqq \{x\in\mathcal{X}\mid \exists v\in V, x=u-v\}. 
	\end{align*}
	
	Then, in the game $G(S)$, we can express $\mathcal{F}(x)$ as $\mathcal{F}(u)=x-S$. 
	Furthermore, Theorem~\ref{thm:basic-principles} can be restated as follows: 

	\begin{thm}\label{thm:relation-P-N}
		Consider $A, B\subset\mathcal{X}$ such that $\mathcal{X}=A\sqcup B$. 
		In the game $G(S)$, 
		we have $A=\mathcal{P}(S) \text{ and } B=\mathcal{N}(S)$ if and only if we have $B=A+S$. 
	\end{thm}

	By this theorem, we can easily derive the following corollary, criterion for $\mathcal{P}$-positions: 

	\begin{cor}\label{thm:criterion-for-P-position}
		For any $A\subset\mathcal{X}$, we have $A=\mathcal{P}(S)$ if and only if we have $\mathcal{X}=A\sqcup(A+S)$. 
	\end{cor}

	\begin{proof}[Proof of Theorem~\ref{thm:relation-P-N}]
		It suffices to show the following: 
		the combination of conditions (I) and (II) in Theorem~\ref{thm:basic-principles} are equivalent to 
		$B\supset A+S$ and $B\subset A+S$, respectively. 

		First, we prove the equivalence $\mathrm{(I)}\Leftrightarrow B\supset A+S$. 
		
		\righta\ We take any $x\in A+S$. 
		There exist $a\in A$ and $s\in S$ such that $x=a+s$. 
		Thus, we have
		\[
			a=x-s\in x-S=\mathcal{F}(x). 
		\]
		If $x\in A$, this contradicts (I).
		Thus, we have $x\in B$. 
		
		\lefta\ We take any $a\in A$ and $x\in \mathcal{F}(a)$. 
		Since $\mathcal{F}(a)=a-S$, there exists $s\in S$ such that $x=a-s$. 
		Suppose that $x\in A$. 
		Then we have $a=x+s\in A+S\subset B$. 
		This contradicts $a\in A$ and $A\cap B=\emptyset$. 
		Thus, we have $x\in B$. 
		This means (I). 
		
		Next, we prove the equivalence $\mathrm{(II)}\Leftrightarrow B\subset A+S$. 
		
		\righta\ We take any $b\in B$. 
		We prove $b\in A+S$. 
		By (II), there exists $s\in S$ such that $b-s\in A$. 
		Thus, we have $b\in A+s\subset A+S$. 
		
		\lefta\ We take any $b\in B$. 
		Since $B\subset A+S$, there exist $a\in A$ and $s\in S$ such that $b=a+s$. 
		Since $a=b-s\in \mathcal{F}(b)$ and $a\in A$, we have (II). 
	\end{proof}

\section{Criteria for the reflexivity}

	In some subtraction games, we often observe pairs of games where the subtraction set and the set of all $\mathcal{P}$-positions appear to be inverted. 
	We call this property ``reflexivity". 
	In this paper, we define this concept as follows:

	\begin{dfn}\label{dfn:reflexivity}
		For a subset $S\subset\mathcal{X}\smallsetminus\{\vec{0}\}$, 
		we define $S^*$ by 
		\[
			S^*\coloneqq\mathcal{P}(S)\smallsetminus\{\vec{0}\}. 
		\]
		We call $S^*$ the dual of $S$. 
		Furthermore, we say that $S$ is reflexive when we have $(S^*)^*=S$. 
	\end{dfn}

	In this paper, we discuss the equivalence of the following three conditions for $S\subset\mathcal{X}\smallsetminus\{\vec{0}\}$: 
		\begin{enumerate}
			\item[(a)] $S$ is reflexive. 
			\item[(b)] $\mathcal{X}=\{\vec{0}\}\sqcup S^*\sqcup S\sqcup (S^*+S)$. 
			\item[(c)] $(S- S)\smallsetminus\{\vec{0}\}\subset\mathcal{N}(S)$. 
		\end{enumerate}
	Namely, (b) and (c) are criteria for the reflexivity. 
	Condition (c) was provided by Larsson \cite{Converge-of-dual}, and (b) is a new criterion. 
	Condition (c) is useful, but it is somewhat difficult to show the equivalence between (a) and (c) directly. 
	Instead, we can see the equivalence between (a) and (c) more clearly via (b). 
	To explain this, we give the following two theorems: 
	
	\begin{thm}[Restatement of Theorem~\ref{thm:criteria-a-and-b-ab}]\label{thm:criteria-a-and-b}
		For any subset $S\subset \mathcal{X}\smallsetminus\{\vec{0}\}$, 
		we have $(a)\Leftrightarrow(b)$. 
	\end{thm}
	\begin{thm}\label{thm:criteria-b-and-c}
		For any subset $S\subset \mathcal{X}\smallsetminus\{\vec{0}\}$, 
		we have $(b)\Leftrightarrow(c)$. 
	\end{thm}
	To prove these theorems, we consider the following lemma, a criterion for $S^*$: 

	\begin{lem}\label{lem:criterion-for-dual}
		For two subsets $S, T\subset \mathcal{X}\smallsetminus\{\vec{0}\}$, 
		\[
			T=S^*\Longleftrightarrow \mathcal{X}=(\{\vec{0}\}\cup T)\sqcup(S\cup (T+S)). 
		\]
	\end{lem}
	\begin{proof}
		The relation $T=S^*$ can be rewritten by $\mathcal{P}(S)=\{\vec{0}\}\cup T$. 
		By applying Corollary~\ref{thm:criterion-for-P-position}, 
	we have 
		\begin{align*}
			\mathcal{P}(S)=\{\vec{0}\}\cup T\Longleftrightarrow
			\mathcal{X}&=(\{\vec{0}\}\cup T)\sqcup((\{\vec{0}\}\cup T)+S) \\
			&=(\{\vec{0}\}\cup T)\sqcup(S\cup (T+S)). \qedhere
		\end{align*}
	\end{proof}
	
	\begin{proof}[Proof of Theorem~\ref{thm:criteria-a-and-b}]
		The set $S$ is reflexive if and only if there exists a set $T$ such that both $S = T^*$ and $T = S^*$ hold. 
		By Lemma~\ref{lem:criterion-for-dual}, we have the following two equivalences: 
		\begin{align*}
			&S=T^*\Longleftrightarrow
			\mathcal{X}=(\{\vec{0}\}\cup S)\sqcup(T\cup (T+S)), \\
			&T=S^*\Longleftrightarrow
			\mathcal{X}=(\{\vec{0}\}\cup T)\sqcup(S\cup (T+S)). 
		\end{align*}
		Therefore, we have the following equivalence: 
		\[
			S=T^*\text{ and }T=S^*\Longleftrightarrow \mathcal{X}=\{\vec{0}\}\sqcup S\sqcup T\sqcup (T+S). 
		\]
		Replacing $T$ by $S^*$, we can rewrite this equivalence as follows: 
		\[
			\text{$S$ is reflexive}\Longleftrightarrow\mathcal{X}=\{\vec{0}\}\sqcup S\sqcup S^*\sqcup (S^*+S). \qedhere
		\]
	\end{proof}
	Next, we prove Theorem~\ref{thm:criteria-b-and-c}. 
	To prove this theorem, we consider the following lemma: 
	
	\begin{lem}\label{lem:rewite-Larsson's-criterion}
		For a subset $S\subset \mathcal{X}\smallsetminus\{\vec{0}\}$, we have
		\[
			(c)\Longleftrightarrow
			S\cap(S^*+S)=\emptyset. 
		\]
	\end{lem}
	\begin{proof}
		Condition (c) is equivalent to the condition $((S-S)\smallsetminus\{\vec{0}\})\cap\mathcal{P}(S)=\emptyset$. 
		Thus, condition (c) can be rephrased as $(S-S)\cap S^*=\emptyset$. 
		We show the equivalence $(S-S)\cap S^*=\emptyset\Leftrightarrow
		S\cap(S^*+S)=\emptyset$. 
		Let us first prove the implication \lefta. 
		Assume that we have the relation $S\cap(S^*+S)=\emptyset$. 
		For any $s_1, s_2\in S$ and $t\in S^*$, we have $s_1\neq s_2+t$. 
		Namely, we have $s_1-s_2\neq t$. 
		Therefore, we have the relation $(S-S)\cap S^*=\emptyset$. 
		The converse can be shown similarly. 
	\end{proof}
	
	\begin{proof}[Proof of Theorem~\ref{thm:criteria-b-and-c}]
		By Lemma~\ref{lem:rewite-Larsson's-criterion}, it suffices to show
		\[
			\textup{(b)}\Longleftrightarrow S\cap(S^*+S)=\emptyset. 
		\]
		The implication \righta\ is trivial, so that it suffices to show the converse. 
		Assume that $S\cap(S^*+S)=\emptyset$. 
		By Lemma~\ref{lem:criterion-for-dual}, we have
		\[
			\mathcal{X}=(\{\vec{0}\}\cup S^*)\sqcup (S\cup (S^*+S)). 
		\]
		We see that $\{\vec{0}\}$ and $S^*$ are disjoint, 
		and $S$ and $S^*+S$ are also disjoint by the assumption. 
		These mean (b). 
	\end{proof}


\section{The minimality of subtraction set}

	The following is the second main theorem of this paper: 
	
	\begin{thm}[Restatement of Theorem~\ref{thm:minimality-ab}]\label{thm:minimality}
		For a subset $S\subset\mathcal{X}\smallsetminus\{\vec{0}\}$, 
		if $S$ is reflexive, then $S$ is minimal in $\mathscr{S}(\mathcal{P}(S))$. 
	\end{thm}
	
	To prove this theorem, our new criterion (b) plays an important role. 
	This is one of the benefits of this criterion. 

	\begin{proof}
		Assume that $S$ is reflexive. 
		Let $S_1$ be a proper subset of $S$. 
		Suppose that $\mathcal{P}(S_1) = \mathcal{P}(S)$ holds.
		Namely, $(S_1)^*=S^*$. 
		Then, by Theorem~\ref{thm:criteria-a-and-b} and Lemma~\ref{lem:criterion-for-dual}, we have 
		\begin{align}
			\mathcal{X}&=\{\vec{0}\}\sqcup S^*\sqcup S\sqcup (S^*+S), \\
			\mathcal{X}&=(\{\vec{0}\}\cup S^*)\sqcup (S_1\cup (S^*+S_1)). 
		\end{align}
		The relation $S_1 \subsetneq S$ is inconsistent with these two relations. 
		Indeed, if we assume $S_1\subsetneq S$, we see that $S^*+S_1\subset S^*+S$. 
		Then the right-hand side of (2) is a proper subset of (1). 
		This is a contradiction. 
	\end{proof}
	

\section{Acknowledgments}

	The author is grateful to Minoru Itoh, Masato Shinoda, Shunichi Kimura and Hiyu Inoue for valuable discussions. 
	In particular, the author thanks Masato Shinoda for suggesting several examples of reflexive subtraction games.

\end{document}